\documentclass[11pt,a4paper,reqno]{amsart}
\usepackage[T1]{fontenc}
\usepackage{lmodern}
\usepackage{amssymb}
\usepackage[a4paper,textwidth=158mm,textheight=237mm,centering,
            headheight=14pt,headsep=6mm,footskip=11mm]{geometry}
\usepackage[bookmarksnumbered=true,colorlinks=true,linkcolor=black,
            citecolor=black,urlcolor=black]{hyperref}
\hypersetup{pdftitle={Interior C2 estimates for the 3-sum Hessian equation},
            pdfauthor={Changyu Ren},
            pdfsubject={Interior Hessian estimates with Dini continuous data},
            pdfkeywords={Sum Hessian equation, three-point maximum principle, Dini continuity}}
\makeatletter
\@ifundefined{subjclassname@2020}{%
  \@namedef{subjclassname@2020}{\textup{2020} Mathematics Subject Classification}}{}
\makeatother
\newtheorem{theorem}{Theorem}[section]
\newtheorem{lemma}[theorem]{Lemma}
\theoremstyle{remark}
\newtheorem{remark}[theorem]{Remark}
\numberwithin{equation}{section}
\newcommand{\R}{\mathbb R}
\newcommand{\dd}{\,\mathrm{d}}
\DeclareMathOperator{\diag}{diag}
\allowdisplaybreaks[1]
\begin{document}

\title[Interior estimates for the 3-sum Hessian equation]
{Interior $C^2$ estimates for the 3-sum Hessian equation}
\author{Changyu Ren}
\address{School of Mathematics, Jilin University, Changchun, China}
\email{rency@jlu.edu.cn}
\thanks{Supported by the National Natural Science Foundation of China
under Grant No.~12571216.}
\date{}

\begin{abstract}
We prove interior Hessian estimates for admissible $C^2$ solutions
of $\sigma_3(D^2u)+\alpha\sigma_2(D^2u)=f$ in $B_1\subset\R^n$,
where $n\ge3$ and $\alpha>0$ is constant. For $f\equiv1$ we obtain
$\sup_{B_{1/2}}|D^2u|\le C\exp(CM^2)$, where $M=\sup_{B_{3/4}}|Du|$
and $C$ depends only on $n$ and $\alpha$. For positive $f=f(x,u,Du)$
we assume local Dini continuity jointly in all variables.
\end{abstract}

\maketitle

\section{Introduction and main results}\label{sec1}

We consider the equation
\begin{equation}\label{eq1.1}
 \sigma_3(D^2u)+\alpha\sigma_2(D^2u)=f(x,u,Du)>0
 \qquad\text{in }B_1\subset\R^n,
\end{equation}
where $n\ge3$ and $\alpha>0$ is a constant. We write $B_r(a)$ for the open
ball of radius $r$ centered at $a$ and $B_r=B_r(0)$. For a real symmetric
matrix $H$ with eigenvalues $\lambda=(\lambda_1,\ldots,\lambda_m)$, set
\[
 \sigma_k(H)=\sigma_k(\lambda)
 =\sum_{1\le i_1<\cdots<i_k\le m}\lambda_{i_1}\cdots\lambda_{i_k},
 \qquad
 \Gamma_k=\{\lambda\in\R^m:\sigma_j(\lambda)>0,\ 1\le j\le k\}.
\]
We write $H\in\Gamma_k$ when $\lambda(H)\in\Gamma_k$.
A $C^2$ solution of \eqref{eq1.1} is called \emph{admissible} if
$D^2u\in\Gamma_2$ throughout the domain. The equation itself supplies the additional inequality
$\sigma_3(D^2u)+\alpha\sigma_2(D^2u)>0$.

The question is whether one can bound the Hessian on an interior ball
in terms of a gradient bound and the data of the equation, without
prescribing boundary values or a lower bound for $D^2u$. Mei and
Yan~\cite[Theorem 1.3 and Remark 1.1]{my} obtained such an estimate under
the additional assumption $D^2u\ge-KI$, with a constant depending on $K$.
We establish an estimate without this assumption for classical solutions
in every dimension $n\ge3$.

\subsection*{Main results}
Throughout the paper we use the notation
\[
 M=\max_{\overline B_{3/4}}|Du|,\qquad
 |D^2u|=\left(\sum_{i,j=1}^n u_{ij}^2\right)^{1/2}.
\]
We first state the estimate for the constant right-hand side.

\begin{theorem}\label{thm1.1}
Let $u\in C^2(B_1)$ be an admissible solution of
\begin{equation}\label{eq1.2}
 \sigma_3(D^2u)+\alpha\sigma_2(D^2u)=1
 \qquad\text{in } B_1\subset\R^n.
\end{equation}
Then
\begin{equation}\label{eq1.3}
 \sup_{B_{1/2}}|D^2u|\le C\exp(CM^2),
\end{equation}
where $C$ depends only on $n$ and $\alpha$.
\end{theorem}

For the general equation, let $f$ be defined on $B_1\times\R\times\R^n$.
The estimate uses only the restriction of $f$ to the compact set
\[
 \mathcal K=\overline B_{3/4}\times u(\overline B_{3/4})\times\overline B_M.
\]
For $P=(x,z,p)$ and $Q=(y,w,q)$ we use the distance
$|P-Q|=|x-y|+|z-w|+|p-q|$. Write
\begin{equation}\label{eq1.4}
 \omega_f(r)=
 \sup_{\substack{P,Q\in\mathcal K\\ |P-Q|\le r}}|f(P)-f(Q)|,
 \qquad
 \mathcal D_f=\int_0^1\frac{\omega_f(r)}{r}\dd r .
\end{equation}
We say that $f$ is locally Dini continuous if the corresponding integral
is finite on every compact subset of its domain.

\begin{theorem}\label{thm1.2}
Let $u\in C^2(B_1)$ be an admissible solution of
\begin{equation}\label{eq1.5}
 \sigma_3(D^2u)+\alpha\sigma_2(D^2u)=f(x,u,Du)
 \qquad\text{in }B_1\subset\R^n.
\end{equation}
If $f$ is positive and locally Dini continuous, then
\begin{equation}\label{eq1.6}
 \sup_{B_{1/2}}|D^2u|
 \le C\exp\!\left[C\big(M^2+\mathcal D_f\big)\right],
\end{equation}
where $C$ depends only on $n,\alpha,\min_{\mathcal K}f$ and
$\max_{\mathcal K}f$.
\end{theorem}

\begin{remark}\label{rem1.3}
Since $\overline B_{3/4}\subset B_1$, the quantity $M$ is finite
for every $u\in C^2(B_1)$. The hypotheses on $f$ impose no growth
condition as $|p|\to\infty$ and no convexity in $p$. For instance, if
$|f(P)-f(Q)|\le K|P-Q|^\beta$ on $\mathcal K$ with $0<\beta\le1$, then
$\mathcal D_f\le K\int_0^1 r^{\beta-1}\dd r=K/\beta$.
More generally, separate uniform Dini moduli in $x,z,p$ suffice on this
product set. Changing one variable at a time bounds $\omega_f$ by their sum.
\end{remark}

\begin{remark}\label{rem1.4}
If \eqref{eq1.2} holds in $B_R$, then for any $p\in\R^n$ the function
$v(x)=R^{-2}\big(u(Rx)-p\cdot Rx\big)$ satisfies the same equation in $B_1$.
Indeed, $Dv(x)=R^{-1}(Du(Rx)-p)$ and $D^2v(x)=D^2u(Rx)$.
Applying \eqref{eq1.3} and taking the infimum over $p$ gives
\[
 \sup_{B_{R/2}}|D^2u|
 \le C\exp\!\left(
 \frac{C}{R^2}\inf_{p\in\R^n}\|Du-p\|_{L^\infty(B_{3R/4})}^2
 \right).
\]
Thus the estimate for the constant equation is invariant under the
addition of an affine function.
\end{remark}

\subsection*{The 2-Hessian equation}
One model for \eqref{eq1.3} is the equation $\sigma_2(D^2u)=1$ on the
branch $\Delta u>0$. In dimension three, Warren and Yuan~\cite{wy} proved
\[
 |D^2u(0)|\le C\exp\!\left[
 C\left(\frac{\|Du\|_{L^\infty(B_R)}}{R}\right)^3\right].
\]
In arbitrary dimensions, McGonagle, Song and Yuan~\cite{msy} obtained
interior Hessian estimates for almost-convex solutions. Shankar and
Yuan~\cite{sy20} proved the estimate under a fixed semiconvexity bound
$D^2u\ge-KI$:
\[
 |D^2u(0)|\le C\exp\!\left[
 C\left(\frac{\|Du\|_{L^\infty(B_R)}}{R}\right)^2\right],
 \qquad C=C(n,K).
\]
They subsequently proved an interior Hessian bound in dimension four
for admissible solutions~\cite{sy25}, and in dimensions $n\ge5$ under
dynamic semiconvexity. Li and Wu~\cite{lw} established an interior
Hessian estimate in every dimension for smooth solutions of the constant
equation, with a bound depending on $n$ and $\|u\|_{L^\infty(B_2)}$.

\newpage
For $\sigma_2(D^2u)=f(x,u,Du)>0$ with $C^2$ data, Guan and
Qiu~\cite{gq} proved an interior Hessian estimate under the condition
$\sigma_3(D^2u)\ge-A$, including convex solutions. Qiu~\cite{qiu}
obtained an interior Hessian estimate in dimension three without this
additional condition. For three-dimensional hypersurface graphs with
prescribed positive scalar curvature, Qiu~\cite{qiuajm} proved an interior
curvature estimate. Fan~\cite{fan} obtained interior Hessian estimates
for positive $C^{1,1}$ data in dimension four and, under dynamic
semiconvexity, in higher dimensions. Li and Wu~\cite[Remark 1.4]{lw}
also stated an extension of their interior estimate to smooth solutions
with positive $C^{1,1}$ data depending on $(x,u,Du)$ in arbitrary dimensions.

For positive spatial data $f=f(x)\in C^\beta$,
$0<\beta<1$, Chen, Zhou and Zhu~\cite{czz} proved interior $C^{2,\beta}$
estimates and the corresponding regularity for admissible viscosity
solutions of the quadratic equation. For data depending on all variables,
Hung, Liu and Trudinger~\cite[Theorem 1.1]{hlt} obtained interior Hessian
estimates in all dimensions when $f$ is Dini continuous in $x$ and
Lipschitz continuous in $u$ and $Du$.
In Theorem~\ref{thm1.2} we allow Dini dependence also on $z$ and $p$
for the sum equation. In particular, the estimate applies when $f$ is
only H\"older continuous in the gradient variable.

\subsection*{Sum and quotient equations}
For the homogeneous cubic equation $\sigma_3(D^2u)=1$, a general interior
Hessian estimate in terms of a gradient bound fails. The obstruction is
already present in Pogorelov's example for the three-dimensional
Monge--Amp\`ere equation~\cite{pog}. Extending a function of three
variables constantly in the remaining variables appends zero eigenvalues
to its Hessian and leaves $\sigma_3$ unchanged. See also Urbas~\cite{urb}
for singular solutions of higher Hessian equations. This raises the
question of how the lower-degree symmetric function in \eqref{eq1.1}
affects the estimate.

Li, Ren and Wang~\cite{lrw} established ellipticity and convexity results
for the admissible set of sums of consecutive elementary symmetric functions.
For the Dirichlet problem with zero boundary data, Liu and Ren~\cite{lr}
proved weighted Pogorelov estimates for sum Hessian equations, including
the cases $k=2,3$. Li and Ren~\cite{lir} obtained a weighted estimate for
top-order sums. Dong, Xu and Zhang~\cite{dxz} proved weighted Pogorelov
estimates for more general sums of Hessian operators.

For the 2-sum $\sigma_2+\alpha\sigma_1$ with constant $\alpha$, the
elementary identity
\[
 \sigma_2(H+aI)=\sigma_2(H)+(n-1)a\sigma_1(H)+\binom n2 a^2
\]
reduces the problem to a 2-Hessian equation by taking
$a=\alpha/(n-1)$. Ren and Sun~\cite{rs} obtained interior Hessian
estimates for certain variable coefficients $\alpha(x)\ge0$
satisfying $D^2\alpha=\beta I$ with constant $\beta$. For the cubic
sum, a scalar translation also produces a trace term. Take $H=D^2u$,
$a=\alpha/(n-2)$ and $V=H+aI$. Expanding the cubic and using
$\sigma_1(H)=\sigma_1(V)-na$ gives
\[
 \begin{aligned}
 \sigma_3(V)
 &=\sigma_3(H)+(n-2)a\sigma_2(H)
     +\binom{n-1}{2}a^2\sigma_1(H)+\binom n3 a^3,\\
 \sigma_3(H)+\alpha\sigma_2(H)
 &=\sigma_3(V)-\binom{n-1}{2}a^2\sigma_1(V)
    +\frac{n(n-1)(n-2)}{3}a^3 .
 \end{aligned}
\]
When the right-hand side equals the last constant, $V\in\Gamma_2$
by monotonicity and $\sigma_3(V)=\binom{n-1}{2}a^2\sigma_1(V)>0$.
Thus $V\in\Gamma_3$ and the equation for $u+a|x|^2/2$ is a
constant Hessian quotient equation for $\sigma_3/\sigma_1$.
For general data the same division by $\sigma_1(V)$ leaves an unknown
trace in the right-hand side. Qiu and Yan~\cite{qy} and Li and
Wu~\cite{lwq} obtained interior Hessian estimates for constant Hessian
quotients $\sigma_k/\sigma_l$ with $k-l=1$ or $2$ in all dimensions.
Lu and Yan~\cite{ly} obtained interior estimates for the corresponding
inhomogeneous quotients with $l\ge1$ and positive log-Lipschitz spatial data.

For the specific sum in \eqref{eq1.1}, Mei and Yan~\cite{my} proved
an interior Hessian estimate for semiconvex admissible solutions
with positive $C^{1,1}$ data. They also constructed, for $4\le k\le
n$, a convex Lipschitz viscosity solution of
$\sigma_k(D^2u)+\sigma_{k-1}(D^2u)=f(x)$ with smooth data which
fails to belong to $C^{1,\beta}$ near the origin for some $\beta>0$.
Theorems~\ref{thm1.1} and~\ref{thm1.2} concern the interior Hessian
bound for the 3-sum. Their constants are independent of any lower
bound for the least eigenvalue of $D^2u$.

\subsection*{Outline of the proof}
We use the three-point maximum principle developed by Hung, Liu and
Trudinger~\cite[Section 2]{hlt}, including their endpoint variations
and reflection. We place the localization term at the middle point,
as in the quotient argument of Lu and Yan~\cite[Section 3]{ly}. Two
issues arise for \eqref{eq1.1}.

First, reflection gives a gain in a single direction $e$ and a loss in
all directions. The direction is determined by the three points and
need not be an eigendirection of the Hessian. In Section~\ref{sec2}
we write the sum as $\sigma_3(H\oplus\alpha)$. The compression to the
orthogonal complement of $(e,0)$ retains the eigenvalue $\alpha$.
This yields the quantitative comparison in Lemma~\ref{lem2.1} and
allows us to control the loss by the directional gain.

Second, a bound on $|Du|$ does not give a modulus for $Du$ at two
arbitrary points. At a maximizing triple the first variations control
the gradient differences by the full penalty $T$, which includes a
localization term. In Section~\ref{sec3} we remove this term by multiplying
the comparison inequality by $\varphi(d)/T$ and subdividing a line segment
in $\mathcal K$. The remaining error is controlled by
$\omega_f(\varphi(d))$, where $\varphi$ is a concave function of the
endpoint distance $d$. In Section~\ref{sec4} we first choose $\varphi$
explicitly for the constant equation. For general data we prescribe
the logarithmic derivative of its inverse. The Dini integral then
controls $\varphi'(0)$, which bounds the second directional derivatives
of $u$.

\section{A matrix comparison for the sum operator}\label{sec2}

For a symmetric $n\times n$ matrix $H$ write
\[
 H\oplus\alpha=\diag(H,\alpha),\qquad
 \sigma_{3,\alpha}(H)=\sigma_3(H)+\alpha\sigma_2(H)
                     =\sigma_3(H\oplus\alpha).
\]
The last identity follows by separating the triple products which
contain $\alpha$ from those which do not. This representation of a sum
of elementary symmetric functions also occurs in the more general
setting of \cite{dxz}. In the present case the admissible set is
\[
 \mathcal A_{3,\alpha}
 =\{H\in\Gamma_2:\sigma_{3,\alpha}(H)>0\}
 =\{H:H\oplus\alpha\in\Gamma_3\}.
\]
Indeed, for $H\in\Gamma_2$ one has
$\sigma_1(H\oplus\alpha)=\sigma_1(H)+\alpha>0$ and
$\sigma_2(H\oplus\alpha)=\sigma_2(H)+\alpha\sigma_1(H)>0$.
Conversely, deleting the eigenvalue $\alpha$ from the spectrum of a
matrix $H\oplus\alpha\in\Gamma_3$ gives $H\in\Gamma_2$.

We use the following properties of the G{\aa}rding cones
\cite{cns,gar,lt}. The cone $\Gamma_k$ is convex and is preserved under
addition of a positive semidefinite matrix. For $k\ge2$, deleting any
one eigenvalue of a matrix in $\Gamma_k$ gives a vector in $\Gamma_{k-1}$. On $\Gamma_k$,
$\sigma_k$ is increasing in the matrix order and $\sigma_k^{1/k}$ is
concave. For $0\le\theta\le1$,
\[
 (\theta H+(1-\theta)X)\oplus\alpha
 =\theta(H\oplus\alpha)+(1-\theta)(X\oplus\alpha).
\]
Consequently $\mathcal A_{3,\alpha}$ is convex and
$\sigma_{3,\alpha}^{1/3}$ is concave there. Also
$(H+P)\oplus\alpha=(H\oplus\alpha)+(P\oplus0)$ for $P\ge0$.
This proves the corresponding monotonicity assertions on
$\mathcal A_{3,\alpha}$. Here and below $X\ge H$ means that $X-H$
is positive semidefinite.

For a vector $\lambda$ we denote by $\sigma_k(\lambda|i)$ the elementary
symmetric function of degree $k$ after deleting $\lambda_i$. For a
matrix $A=(a_{ij})$ of order $m$, $A|p$ denotes the principal submatrix
obtained by deleting row $p$ and column $p$ in the chosen coordinates.
We use $\sigma_0=1$ and $\sigma_k(A)=0$ when $k>m$. Expansion in
principal minors gives
\begin{equation}\label{eq2.1}
 \sigma_k^{pp}(A)=\frac{\partial\sigma_k(A)}{\partial a_{pp}}
 =\sigma_{k-1}(A|p),\qquad
 \sum_{p=1}^m\sigma_k^{pp}(A)=(m-k+1)\sigma_{k-1}(A).
\end{equation}
For the first identity, only minors containing index $p$ contribute to
the derivative. In each such minor the derivative is the cofactor
of the entry $a_{pp}$. In the sum over $p$, a fixed minor of order $k-1$
occurs once for each of the $m-k+1$ indices outside its index set.
In particular, if $A=\diag(\lambda)$, then
$\sigma_k^{pp}(A)=\sigma_{k-1}(\lambda|p)$.

The next lemma compares a rank-one increase with a simultaneous decrease
in all $n$ variables. Its estimates use only an upper bound for $H_{ee}$
in the prescribed direction.

\begin{lemma}\label{lem2.1}
Let $H,X\in\mathcal A_{3,\alpha}$ and let $e$ be a unit vector in
$\R^n$. Choose an orthonormal basis of $\R^n$ with first vector $e$
and write
\[
 H\oplus\alpha=
 \begin{pmatrix}H_{ee}&b^T\\ b&B\end{pmatrix},
 \qquad H_{ee}=e^THe.
\]
Then $B\in\Gamma_2$. If $h,l\ge0$ and $X\ge H+he\otimes e-lI$, then
\begin{equation}\label{eq2.2}
 \begin{aligned}
 \sigma_{3,\alpha}(X)-\sigma_{3,\alpha}(H)
 \ge{}& h\sigma_2(B)\\
 &-(n-1)l\big[\sigma_2(B)+(H_{ee}+h)\sigma_1(B)\big].
 \end{aligned}
\end{equation}
If $\sigma_{3,\alpha}(H)\ge f_0>0$ and $H_{ee}\le w$ with $w\ge1$, then
\begin{equation}\label{eq2.3}
 w\sigma_2(B)\ge c,\qquad \sigma_1(B)\le Cw\sigma_2(B),
\end{equation}
where $c,C>0$ depend only on $n,\alpha$ and $f_0$.
\end{lemma}

\begin{proof}
\emph{The compression and its principal minors.}
Conjugating $H\oplus\alpha$ by $\diag(-1,1,\ldots,1)$ changes $b$
to $-b$ and preserves the spectrum. By convexity,
\[
 \frac12\begin{pmatrix}H_{ee}&b^T\\ b&B\end{pmatrix}
 +\frac12\begin{pmatrix}H_{ee}&-b^T\\-b&B\end{pmatrix}
 =\begin{pmatrix}H_{ee}&0\\0&B\end{pmatrix}\in\Gamma_3 .
\]
We can now delete the eigenvalue $H_{ee}$ to conclude that
$B\in\Gamma_2$. This averaging step is useful because $e$ need not
be an eigenvector of $H$.

Diagonalize $B$ within the orthogonal complement of the first coordinate
axis, denote its eigenvalues by $\lambda_1,\ldots,\lambda_n$, and
continue to write $b$ for the transformed column. The principal minors
of orders two and three that contain the first index are respectively
\[
 H_{ee}\lambda_i-b_i^2,\qquad
 \det\begin{pmatrix}
 H_{ee}&b_i&b_j\\ b_i&\lambda_i&0\\ b_j&0&\lambda_j
 \end{pmatrix}
 =H_{ee}\lambda_i\lambda_j-b_i^2\lambda_j-b_j^2\lambda_i
 \quad(i<j).
\]
Summing these expressions and adding the minors of $B$ yields
\begin{align}
 \sigma_2(H\oplus\alpha)
 &=\sigma_2(B)+H_{ee}\sigma_1(B)-|b|^2,\label{eq2.4}\\
 \sigma_{3,\alpha}(H)
 &=H_{ee}\sigma_2(B)+\sigma_3(B)-\sum_{i=1}^n\sigma_1(\lambda|i)b_i^2
 \notag\\
 &\le H_{ee}\sigma_2(B)+\sigma_3(B).\label{eq2.5}
\end{align}
In the sum of the third-order minors the coefficient of $-b_i^2$ is
$\sum_{j\ne i}\lambda_j=\sigma_1(\lambda|i)$.
This coefficient is positive since $\sigma_1(B)>0$ and
$\sigma_1(B)^2=\sum_i\lambda_i^2+2\sigma_2(B)>\lambda_i^2$.

\medskip\noindent
\emph{Proof of \eqref{eq2.2}.}
Put $H_h=H+he\otimes e$. This matrix is admissible by monotonicity.
Only the first diagonal entry changes, so the equality in \eqref{eq2.5}
gives the exact increment
\[
 \sigma_{3,\alpha}(H_h)-\sigma_{3,\alpha}(H)=h\sigma_2(B).
\]
To estimate the loss from subtracting $lI$, consider $H_h-tI$ for
$t\ge0$ as long as this matrix remains admissible. By ellipticity
and \eqref{eq2.1},
\[
 \begin{aligned}
 0\le-\frac{\mathrm d}{\mathrm dt}\sigma_{3,\alpha}(H_h-tI)
 &=\sum_{p=1}^n\sigma_3^{pp}((H_h-tI)\oplus\alpha)\\
 &\le\sum_{p=1}^{n+1}\sigma_3^{pp}((H_h-tI)\oplus\alpha)\\
 &=(n-1)\sigma_2((H_h-tI)\oplus\alpha)\\
 &\le(n-1)\sigma_2(H_h\oplus\alpha)\\
 &\le(n-1)\big[\sigma_2(B)+(H_{ee}+h)\sigma_1(B)\big].
 \end{aligned}
\]
The sum in the first line stops at $n$ because the last diagonal
entry $\alpha$ is fixed. Adding the nonnegative derivative with respect
to that entry gives the coefficient $(n+1)-3+1=n-1$ in the third line.
The last two inequalities follow from the monotonicity of $\sigma_2$
on $\Gamma_2$ and from \eqref{eq2.4}, respectively.

If $H_h-lI$ is admissible, so is $H_h-tI=(H_h-lI)+(l-t)I$ for
$0\le t\le l$. Set $t_0=l$. The hypothesis on $X$ gives
$\sigma_{3,\alpha}(X)\ge\sigma_{3,\alpha}(H_h-t_0 I)$.
If $H_h-lI$ is outside $\mathcal A_{3,\alpha}$, take $t_0$ to be the
first time at which the path meets its boundary. Then $0<t_0\le l$
and $(H_h-t_0I)\oplus\alpha\in\partial\Gamma_3$.
On $\overline{\Gamma}_3$ the Maclaurin inequalities read
\[
 \frac{\sigma_1}{n+1}\ge
 \left(\frac{\sigma_2}{\binom{n+1}{2}}\right)^{1/2}\ge
 \left(\frac{\sigma_3}{\binom{n+1}{3}}\right)^{1/3}.
\]
If $\sigma_3$ were positive at this boundary point, both $\sigma_1$
and $\sigma_2$ would be positive, placing the point in the open cone.
Hence $\sigma_{3,\alpha}(H_h-t_0I)=0<\sigma_{3,\alpha}(X)$.

In both cases we may integrate the derivative bound up to $t_0$,
using continuity at the endpoint. We obtain
\[
 \begin{aligned}
 \sigma_{3,\alpha}(H_h)-\sigma_{3,\alpha}(X)
 &\le\sigma_{3,\alpha}(H_h)-\sigma_{3,\alpha}(H_h-t_0I)\\
 &\le(n-1)t_0\big[\sigma_2(B)+(H_{ee}+h)\sigma_1(B)\big].
 \end{aligned}
\]
By \eqref{eq2.4} the bracket equals
$\sigma_2(H_h\oplus\alpha)+|b|^2>0$, so $t_0$ can be replaced by $l$.
Substitution of the exact increment proves \eqref{eq2.2}.

\medskip\noindent
\emph{A Newton inequality without a sign assumption.}
We will use
\begin{equation}\label{eq2.6}
 3\sigma_1(D)\sigma_3(D)\le2\sigma_2(D)^2
\end{equation}
for an arbitrary real symmetric matrix $D$ of order $m\ge2$.
The case $\sigma_2(D)<0$ will be needed. To see the range of validity,
suppose $m\ge3$. Differentiate the real-rooted polynomial
\[
 \det(tI+D)=t^m+\sigma_1(D)t^{m-1}+\sigma_2(D)t^{m-2}
             +\sigma_3(D)t^{m-3}+\cdots
\]
$m-3$ times and divide by the leading coefficient $m!/3!$.
By Rolle's theorem the resulting cubic $t^3+a_1t^2+a_2t+a_3$ has only
real roots, where
\[
 a_1=\frac{3\sigma_1(D)}m,\qquad
 a_2=\frac{6\sigma_2(D)}{m(m-1)},\qquad
 a_3=\frac{6\sigma_3(D)}{m(m-1)(m-2)} .
\]
If $a_3\ne0$, the reciprocal polynomial $1+a_1t+a_2t^2+a_3t^3$
also has only real roots. Its derivative has discriminant
$4a_2^2-12a_1a_3\ge0$. Substitution gives
\[
 3\sigma_1(D)\sigma_3(D)
 \le\frac{2(m-2)}{m-1}\sigma_2(D)^2\le 2\sigma_2(D)^2.
\]
If $a_3=0$ or $m=2$, the left-hand side of \eqref{eq2.6} vanishes.

\medskip\noindent
\emph{Proof of \eqref{eq2.3}.}
Apply \eqref{eq2.6} first to $B$. Since $B\in\Gamma_2$,
$\sigma_1(B)\ge\sqrt{2\sigma_2(B)}>0$. From \eqref{eq2.5} we obtain
\[
 f_0\le w\sigma_2(B)+\frac{2\sigma_2(B)^2}{3\sigma_1(B)}
 \le w\sigma_2(B)+\frac{\sqrt2}{3}\sigma_2(B)^{3/2}.
\]
If $\sigma_2(B)\le1$, the last term is at most $w\sigma_2(B)$ since
$w\ge1$. If $\sigma_2(B)>1$, then $w\sigma_2(B)>1$. Thus the first
inequality in \eqref{eq2.3} holds with $c=\min\{1,f_0/2\}$.

We next use the fact that the deleted direction $(e,0)$ lies in the
original $\R^n$. The added direction is orthogonal to it. In a basis
adapted to these two directions, $B=D\oplus\alpha$, where $D$ is the
compression of $H$ to $e^\perp$ in $\R^n$. Deleting $\alpha$ from the
spectrum of $B\in\Gamma_2$ gives $\sigma_1(D)>0$, and
\[
 \sigma_1(B)=\sigma_1(D)+\alpha,\qquad
 \sigma_2(B)=\sigma_2(D)+\alpha\sigma_1(D).
\]
If $\sigma_2(B)\ge\alpha\sigma_1(D)/2$, then
\[
 \sigma_1(B)\le\alpha+\frac2\alpha\sigma_2(B)
 \le\left(\frac{\alpha}{c}+\frac2\alpha\right)w\sigma_2(B).
\]
In the remaining case, $0<\sigma_2(B)<\alpha\sigma_1(D)/2$ gives
\[
 -\alpha\sigma_1(D)<\sigma_2(D)<-\frac{\alpha}{2}\sigma_1(D).
\]
Since $-\sigma_2(D)>0$, we can multiply the inequality
$-\sigma_2(D)<\alpha\sigma_1(D)$ by $-\sigma_2(D)$ to obtain
\[
 \sigma_2(D)^2\le-\alpha\sigma_1(D)\sigma_2(D).
\]
Applying \eqref{eq2.6} to $D$ and using this bound gives
\[
 \begin{aligned}
 \sigma_3(B)
 &=\sigma_3(D)+\alpha\sigma_2(D)\\
 &\le\frac{2\sigma_2(D)^2}{3\sigma_1(D)}+\alpha\sigma_2(D)\\
 &\le-\frac{2\alpha}{3}\sigma_2(D)+\alpha\sigma_2(D)
 =\frac{\alpha}{3}\sigma_2(D)
 \le-\frac{\alpha^2}{6}\sigma_1(D).
 \end{aligned}
\]
This calculation includes $n=3$, when $D$ has order two.
Returning to \eqref{eq2.5} gives
\[
 0<\sigma_{3,\alpha}(H)
 \le w\sigma_2(B)-\frac{\alpha^2}{6}\sigma_1(D).
\]
Hence $\sigma_1(D)\le6w\sigma_2(B)/\alpha^2$.
Adding $\alpha\le(\alpha/c)w\sigma_2(B)$ proves \eqref{eq2.3}.
\end{proof}

The role of $\alpha>0$ can be seen directly. If $\alpha=0$, take
$H=\diag(L,L,L^{-2},0,\ldots,0)$, $e=e_1$ and $w=L\ge1$.
Then $\sigma_3(H)=1$ and $w\sigma_2(B)=1$, whereas
$\sigma_1(B)=L+L^{-2}\to\infty$ as $L\to\infty$. Thus the second
inequality in \eqref{eq2.3} fails for the cubic operator alone.

\section{The three-point comparison}\label{sec3}

We derive a necessary inequality at a positive maximum of a weighted
second difference. The inequality involves only a scalar function of
the distance between the endpoints. This will allow us to treat both
right-hand sides with the same comparison argument.

Set
\[
 f_0=\min_{\mathcal K} f,\qquad
 L=1+M,\qquad \kappa=128L,\qquad A=4L.
\]
For the constant equation we take $f_0=1$ and $\omega_f\equiv0$.
Fix $a\in B_{1/2}$. Let $0<\delta\le1/16$ and let
$\varphi\in C^1([0,\delta])\cap C^2((0,\delta))$ be concave with
\[
 \varphi(0)=0,\qquad \varphi(\delta)=A,\qquad \varphi'\ge L .
\]
Consider triples of points $x,y,z\in\overline B_{1/4}(a)$ of the form
\[
 y=x+se,\qquad z=x-te,\qquad |e|=1,\qquad s,t\ge0,\qquad d=s+t\le\delta.
\]
For $d>0$ we have $x=(ty+sz)/d$. Following the three-point construction
of \cite{hlt,ly}, set
\begin{equation}\label{eq3.1}
 T=\varphi(d)+\kappa|x-a|^2,\qquad
 Z=\frac{tu(y)+su(z)}d-u(x)-\frac{st}{2d}T .
\end{equation}
Since $ty+sz=dx$, the weighted difference of $u$ vanishes on affine functions.
The localization term depends only on the middle point $x$ and vanishes
when $x=a$.

We regard $Z$ as a function of $(x,e,s,t)$ on the compact set just
described, and put $Z=0$ at $d=0$. To check continuity, observe that
$\overline B_{1/4}(a)\subset B_{3/4}$, so the gradient bound yields
\[
 \left|\frac{tu(y)+su(z)}d-u(x)\right|
 \le\frac{t|u(y)-u(x)|+s|u(z)-u(x)|}{d}
 \le\frac{2Mst}{d}.
\]
Since $st/d\le d/4$ and $T$ is bounded, $Z$ tends to zero uniformly
as $d\downarrow0$. Also $Z=0$ if $s=0$ or $t=0$.

\begin{lemma}\label{lem3.1}
Suppose that $u$ satisfies the hypotheses of Theorem~\ref{thm1.1} or
Theorem~\ref{thm1.2}. If the maximum of $Z$ is positive, then at a
maximizing triple $0<d<\delta$ and
\begin{equation}\label{eq3.2}
 \frac{\varphi(d)}{d\varphi'(d)}-1
 \le C_0\big[\kappa\varphi(d)+\omega_f(\varphi(d))\big],
\end{equation}
where $C_0\ge1$ depends only on $n,\alpha$ and $f_0$.
In particular, if \eqref{eq3.2} fails for all $0<d<\delta$, then
\begin{equation}\label{eq3.3}
 \sup_{B_{1/2}}|D^2u|\le n\varphi'(0).
\end{equation}
\end{lemma}

\begin{proof}
The preceding estimate implies
\[
 Z\le \frac{st}{2d}(4M-T).
\]
At a positive maximum $s,t>0$ and $T<4M$. If $d=\delta$, then
$T\ge A=4L>4M$. If any of the three points lies on
$\partial B_{1/4}(a)$, then $|x-a|\ge1/4-\delta\ge3/16$ and
$T\ge\kappa(3/16)^2=9L/2>4M$. Both alternatives are impossible.
Thus all three points are interior and $0<d<\delta$. Concavity gives
$\varphi(d)=\int_0^d\varphi'(r)\dd r\ge d\varphi'(d)$, whence
\begin{equation}\label{eq3.4}
 Ld\le d\varphi'(d)\le\varphi(d)\le T<4M.
\end{equation}
The strict inequalities for the domain constraints ensure that every
variation below is allowed for sufficiently small parameters of either
sign. The calculations are made at this fixed maximum.

\medskip\noindent
\emph{Step 1. Gradient differences.}
First hold $x$ and the ratios $s/d,t/d$ fixed. For any $\xi\in\R^n$
vary the endpoint difference $de$ to $de+\tau\xi$, so that
\[
 y_\tau=x+\frac{s}{d}(de+\tau\xi),\qquad
 z_\tau=x-\frac{t}{d}(de+\tau\xi),\qquad d_\tau=|de+\tau\xi|.
\]
Here $e_\tau=(de+\tau\xi)/d_\tau$,
$s_\tau=sd_\tau/d$ and $t_\tau=td_\tau/d$. In particular,
\[
 \frac{s_\tau t_\tau}{d_\tau}=\frac{st}{d^2}d_\tau,\qquad
 \left.\frac{\mathrm d}{\mathrm d\tau}d_\tau\right|_{\tau=0}=e\cdot\xi .
\]
The coefficients of $u(y_\tau)$ and $u(z_\tau)$ are unchanged, whereas
the derivative of the distance factor in the penalty is
\[
 \left.\frac{\mathrm d}{\mathrm d\tau}
 \big\{d_\tau[\varphi(d_\tau)+\kappa|x-a|^2]\big\}\right|_{\tau=0}
 =(T+d\varphi'(d))e\cdot\xi.
\]
The first variation of $Z$ therefore gives
\[
 0=\frac{st}{d^2}\left[
 (Du(y)-Du(z))\cdot\xi-\frac12(T+d\varphi'(d))e\cdot\xi
 \right].
\]
As $st>0$ and $\xi$ is arbitrary, we obtain the vector identity
\begin{equation}\label{eq3.5}
 Du(y)-Du(z)=\frac12(T+d\varphi'(d))e .
\end{equation}

Next translate $x,y,z$ simultaneously by $\tau\xi$. The direction and
both lengths remain fixed. Differentiating the three values of $u$ and
the term $\kappa|x-a|^2$ gives
\[
 0=\left[
 \frac{tDu(y)+sDu(z)}d-Du(x)-\frac{\kappa st}{d}(x-a)
 \right]\cdot\xi.
\]
Hence
\begin{equation}\label{eq3.6}
 \frac{tDu(y)+sDu(z)}d-Du(x)=\frac{\kappa st}{d}(x-a).
\end{equation}
Subtracting the weighted average in \eqref{eq3.6} from each endpoint
gradient and then adding it back gives
\[
 \begin{aligned}
 Du(y)-Du(x)&=\frac{s}{d}(Du(y)-Du(z))+\frac{\kappa st}{d}(x-a),\\
 Du(z)-Du(x)&=-\frac{t}{d}(Du(y)-Du(z))+\frac{\kappa st}{d}(x-a).
 \end{aligned}
\]
By \eqref{eq3.4} and \eqref{eq3.5}, $|Du(y)-Du(z)|\le T$.
Using $|x-a|\le1/4$ and $st\le d^2/4$, we conclude that
\[
 \max\{|Du(y)-Du(x)|,|Du(z)-Du(x)|\}
 \le T+\frac{\kappa d}{16}=T+8Ld\le9T .
\]
For $v=y,z$ we also have $|v-x|+|u(v)-u(x)|\le(1+M)d\le T$.
Thus the distance from $(x,u(x),Du(x))$ to either endpoint in the
parameter space of \eqref{eq1.4} is at most $10T$. All three parameter
values belong to $\mathcal K$. Writing $f[v]=f(v,u(v),Du(v))$ for
$v=x,y,z$, we have proved
\begin{equation}\label{eq3.7}
 f[x]-\min\{f[y],f[z]\}\le\omega_f(10T).
\end{equation}
This estimate uses the joint continuity of $f$ only at the last step.
In particular, no derivative of $f$ occurs in the first variations.

\medskip\noindent
\emph{Step 2. Second derivatives at the endpoints.}
Keeping $x,e,t$ fixed, vary $s$. We have
\[
 dZ=tu(x+se)+su(z)-(s+t)u(x)
       -\tfrac12 st[\varphi(s+t)+\kappa|x-a|^2].
\]
Here $d$ varies with $s$. Nevertheless, at the maximum of $Z$ we have
$Z_s=0$ and $Z_{ss}\le0$, and hence $(dZ)_{ss}=dZ_{ss}+2Z_s\le0$.
Since
\[
 \frac{\partial^2}{\partial s^2}\big[s\varphi(s+t)\big]
 =2\varphi'(d)+s\varphi''(d),
\]
we find
\[
 0\ge(dZ)_{ss}=t\left[u_{ee}(y)-\varphi'(d)
                         -\tfrac{s}{2}\varphi''(d)\right].
\]
With $x,e,s$ fixed, the second derivative of $u(x-te)$ with respect to
$t$ is $u_{ee}(z)$. The same product rule gives
\[
 0\ge dZ_{tt}+2Z_t=(dZ)_{tt}
 =s\left[u_{ee}(z)-\varphi'(d)-\tfrac{t}{2}\varphi''(d)\right].
\]
Using $s,t>0$ and $\varphi''\le0$ in the last two inequalities yields
\begin{equation}\label{eq3.8}
 u_{ee}(y)\le\varphi'(d),\qquad u_{ee}(z)\le\varphi'(d).
\end{equation}

Let $\mathcal R=I-2e\otimes e$ be reflection across $e^\perp$ and set
\[
 H=\mathcal R\,\frac{tD^2u(y)+sD^2u(z)}{d}\,\mathcal R.
\]
Since $\mathcal Re=-e$, \eqref{eq3.8} implies
$H_{ee}=(tu_{ee}(y)+su_{ee}(z))/d\le\varphi'(d)$.
The admissible set is convex and invariant under orthogonal conjugation,
so $H\in\mathcal A_{3,\alpha}$. By concavity of $\sigma_{3,\alpha}^{1/3}$
and \eqref{eq1.1},
\[
 \sigma_{3,\alpha}(H)^{1/3}
 \ge\frac{t f[y]^{1/3}+s f[z]^{1/3}}{d}
 \ge\min\{f[y],f[z]\}^{1/3}.
\]
Cubing this inequality and applying \eqref{eq3.7} gives
\begin{equation}\label{eq3.9}
 \sigma_{3,\alpha}(H)\ge f_0,\qquad
 \sigma_{3,\alpha}(D^2u(x))-\sigma_{3,\alpha}(H)\le\omega_f(10T).
\end{equation}

\medskip\noindent
\emph{Step 3. The reflected variation.}
To compare $D^2u(x)$ with $H$, take any $\xi\in\R^n$, put
$\xi_e=e\cdot\xi$, and move the three points along
\[
 x_\tau=x+\tau\xi,\qquad
 y_\tau=y+\tau\mathcal R\xi,\qquad
 z_\tau=z+\tau\mathcal R\xi .
\]
The identity $\mathcal R\xi-\xi=-2\xi_e e$ gives
\[
 y_\tau-x_\tau=(s-2\tau\xi_e)e,\qquad
 x_\tau-z_\tau=(t+2\tau\xi_e)e.
\]
Thus the direction $e$ and distance $d$ are fixed, while the two
weights vary. In particular, $s_\tau=s-2\tau\xi_e$,
$t_\tau=t+2\tau\xi_e$, and
\[
 \begin{aligned}
 s_\tau t_\tau&=st+2\tau(s-t)\xi_e-4\tau^2\xi_e^2,\\
 T_\tau&=T+2\kappa\tau(x-a)\cdot\xi+\kappa\tau^2|\xi|^2.
 \end{aligned}
\]

We compute each contribution to the second derivative of $dZ$.
In the next two displays primes denote differentiation along this
variation at $\tau=0$. Since the velocities are constant, the product
rule gives
\[
 \begin{aligned}
 \bigl[t_\tau u(y_\tau)\bigr]''
 &=t(\mathcal R\xi)^TD^2u(y)\mathcal R\xi
     +4\xi_e Du(y)\cdot\mathcal R\xi,\\
 \bigl[s_\tau u(z_\tau)\bigr]''
 &=s(\mathcal R\xi)^TD^2u(z)\mathcal R\xi
     -4\xi_e Du(z)\cdot\mathcal R\xi,\\
 \bigl[d\,u(x_\tau)\bigr]''&=d\,\xi^TD^2u(x)\xi .
 \end{aligned}
\]
Multiplying the expansions of $s_\tau t_\tau$ and $T_\tau$ and
collecting the coefficient of $\tau^2$, we get
\[
 -\tfrac12\bigl[s_\tau t_\tau T_\tau\bigr]''
 =4T\xi_e^2-4\kappa(s-t)\xi_e(x-a)\cdot\xi-\kappa st|\xi|^2 .
\]
Because $\mathcal R^T=\mathcal R$ and $d$ is fixed, the inequality
$(dZ)''=dZ''\le0$ becomes
\begin{equation}\label{eq3.10}
 \begin{aligned}
 0\ge{}&d\,\xi^T(H-D^2u(x))\xi
          +4\xi_e(Du(y)-Du(z))\cdot\mathcal R\xi\\
       &+4T\xi_e^2-4\kappa(s-t)\xi_e(x-a)\cdot\xi-\kappa st|\xi|^2 .
 \end{aligned}
\end{equation}
We can now evaluate the gradient term exactly.
Since $e\cdot\mathcal R\xi=-\xi_e$, \eqref{eq3.5} gives
\[
 \begin{aligned}
 4\xi_e(Du(y)-Du(z))\cdot\mathcal R\xi+4T\xi_e^2
 &=-2(T+d\varphi'(d))\xi_e^2+4T\xi_e^2\\
 &=2(T-d\varphi'(d))\xi_e^2.
 \end{aligned}
\]
By \eqref{eq3.4}, $\kappa|x-a|^2=T-\varphi(d)\le T-d\varphi'(d)$.
We use part of the directional term to absorb the mixed product. More
precisely, $2ab\le a^2+b^2$ gives
\[
 \begin{aligned}
 4\kappa|s-t|\,|\xi_e|\,|(x-a)\cdot\xi|
 &\le\kappa|x-a|^2\xi_e^2+4\kappa(s-t)^2|\xi|^2\\
 &\le(T-d\varphi'(d))\xi_e^2+4\kappa(s-t)^2|\xi|^2 .
 \end{aligned}
\]
Substitution into \eqref{eq3.10} yields
\[
 d\,\xi^T(D^2u(x)-H)\xi
 \ge (T-d\varphi'(d))\xi_e^2-\kappa[4(s-t)^2+st]|\xi|^2.
\]
Since $4(s-t)^2+st=4d^2-15st\le4d^2$ and
$\xi_e^2=\xi^T(e\otimes e)\xi$, division by $d$ and the arbitrariness
of $\xi$ prove the matrix inequality
\begin{equation}\label{eq3.11}
 D^2u(x)\ge H+\left(\frac Td-\varphi'(d)\right)e\otimes e-4\kappa d I .
\end{equation}

\medskip\noindent
\emph{Step 4. Reduction to the scalar inequality.}
In Lemma~\ref{lem2.1} take
\[
 X=D^2u(x),\qquad w=\varphi'(d),\qquad h=T/d-\varphi'(d),
 \qquad l=4\kappa d.
\]
By \eqref{eq3.4} and Step 2, $w\ge1$, $h\ge0$ and
$H_{ee}+h\le T/d$. Write $B=(H\oplus\alpha)|1$ in the orthonormal
basis with first vector $(e,0)$ used in Lemma~\ref{lem2.1}.
As $\sigma_1(B)>0$, combining \eqref{eq2.2}, \eqref{eq3.9} and
\eqref{eq3.11} gives
\[
 \left(\frac Td-w\right)\sigma_2(B)
 \le\omega_f(10T)+4(n-1)\kappa d
       \left[\sigma_2(B)+\frac Td\sigma_1(B)\right].
\]
Both bounds in \eqref{eq2.3} are now needed. Dividing by
$w\sigma_2(B)>0$ and using $d/w\le d\le T$, we find
\begin{equation}\label{eq3.12}
 \begin{aligned}
 \frac{T}{dw}-1
 &\le\frac{\omega_f(10T)}{w\sigma_2(B)}
   +4(n-1)\kappa\left[\frac d w+\frac{T\sigma_1(B)}{w\sigma_2(B)}\right]\\
 &\le \frac1c\,\omega_f(10T)+4(n-1)(1+C)\kappa T .
 \end{aligned}
\end{equation}
Here $c,C$ are the constants in \eqref{eq2.3}.

The argument of $\omega_f$ in \eqref{eq3.12} still depends on $x-a$.
To eliminate this dependence, multiply by $\varphi(d)/T$. Since this
factor is at most one, the left-hand side satisfies
\[
 \frac{\varphi(d)}{d\varphi'(d)}-1
 \le\frac{\varphi(d)}{dw}-\frac{\varphi(d)}T
 =\frac{\varphi(d)}T\left(\frac{T}{dw}-1\right).
\]
For the right-hand side, $u(\overline B_{3/4})$ is a closed interval
by continuity and connectedness, so $\mathcal K$ is convex.
Given $P,Q\in\mathcal K$ with $|P-Q|\le10T$, partition the segment
$[P,Q]$ into $N=\lceil10T/\varphi(d)\rceil$ equal parts. Each has length
at most $\varphi(d)$. Summing the $N$ differences of $f$ and taking the
supremum over $P,Q$ yields
\[
 \omega_f(10T)\le N\omega_f(\varphi(d))
 \le\frac{11T}{\varphi(d)}\omega_f(\varphi(d)),
\]
where the last inequality uses $T/\varphi(d)\ge1$.
Consequently the factor $\varphi(d)/T$ removes the localization term
from both summands in the last line of \eqref{eq3.12}. This proves
\eqref{eq3.2} with
\[
 C_0=\max\{1,11/c,4(n-1)(1+C)\}.
\]
In particular this choice is uniform in $a,\delta$ and $\varphi$.

\medskip\noindent
\emph{Step 5. Passage to second derivatives.}
If \eqref{eq3.2} fails for every $0<d<\delta$, the preceding argument
rules out a positive maximum for every $a\in B_{1/2}$. Take $x=a$ and
$s=t=r$ with $0<2r<\delta$ in \eqref{eq3.1}. Then $d=2r$ and
$T=\varphi(2r)$, so $Z\le0$ reads
\[
 \tfrac12[u(a+re)+u(a-re)]-u(a)\le\tfrac r4\varphi(2r).
\]
Multiplication by $2/r^2$ gives
\[
 \frac{u(a+re)+u(a-re)-2u(a)}{r^2}\le\frac{\varphi(2r)}{2r}.
\]
By Taylor's formula the numerator on the left is
$r^2u_{ee}(a)+o(r^2)$. Since $\varphi(0)=0$, letting $r\downarrow0$
gives $u_{ee}(a)\le\varphi'(0)$ for every unit vector $e$.
Summing over an orthonormal basis gives $\Delta u(a)\le n\varphi'(0)$.
Finally, admissibility implies $\Delta u>0$ and
\[
 |D^2u|^2=(\Delta u)^2-2\sigma_2(D^2u)<(\Delta u)^2 .
\]
Thus $|D^2u(a)|\le n\varphi'(0)$, proving \eqref{eq3.3}.
\end{proof}

\section{Proofs of the main theorems}\label{sec4}

We keep the notation of Section~\ref{sec3} and set
$\gamma=4C_0\kappa$. The elementary inequality
\begin{equation}\label{eq4.1}
 \frac{q}{1-e^{-q}}-1\ge\frac q2,\qquad q>0,
\end{equation}
will be used in both proofs. After multiplication by $2(1-e^{-q})$,
it is equivalent to $q-2+(q+2)e^{-q}\ge0$. The expression on the left
vanishes at zero and has derivative $1-(q+1)e^{-q}\ge0$ by
$e^q\ge1+q$. This proves \eqref{eq4.1}.

\subsection*{The constant right-hand side}

\begin{proof}[Proof of Theorem~\ref{thm1.1}]
Here $\omega_f=0$ and $C_0$ depends only on $n$ and $\alpha$.
We seek a concave function for which the left-hand side of
\eqref{eq3.2} exceeds $C_0\kappa\varphi(d)$. In view of
\eqref{eq4.1} with $q=\gamma\varphi(d)$, it suffices to arrange that
\[
 d\varphi'(d)=\frac{1-e^{-\gamma\varphi(d)}}{\gamma}.
\]
Multiplication by $\gamma e^{\gamma\varphi(d)}$ gives
$d(e^{\gamma\varphi(d)}-1)'=e^{\gamma\varphi(d)}-1$.
Thus $(e^{\gamma\varphi(d)}-1)/d$ is constant for $d>0$.
Imposing $\varphi(\delta)=A$ and $\varphi'(\delta)=L$ makes this
constant equal to $(e^{\gamma\varphi})'(\delta)=\gamma Le^{\gamma A}$.
Solving for $\delta$ and $\varphi$, we take
\begin{equation}\label{eq4.2}
 \delta=\frac{1-e^{-\gamma A}}{\gamma L},\qquad
 \varphi(d)=\frac1\gamma\log(1+\gamma Le^{\gamma A}d),
 \qquad 0\le d\le\delta.
\end{equation}
Since $C_0\ge1$, $\kappa=128L$ and $L\ge1$,
$0<\delta<1/(\gamma L)\le1/512$. The endpoint values are
$\varphi(0)=0$ and $\varphi(\delta)=A$. Direct differentiation gives
\[
 \varphi'(d)=\frac{Le^{\gamma A}}{1+\gamma Le^{\gamma A}d}
 \ge\varphi'(\delta)=L,\qquad
 \varphi''(d)=-\gamma\varphi'(d)^2<0.
\]
Thus all the hypotheses on the comparison function hold. For $d>0$,
\[
 \frac{\varphi(d)}{d\varphi'(d)}-1
 =\frac{\gamma\varphi(d)}{1-e^{-\gamma\varphi(d)}}-1
 \ge\frac{\gamma}{2}\varphi(d)
 =2C_0\kappa\varphi(d)>C_0\kappa\varphi(d).
\]
It follows that \eqref{eq3.2} cannot hold. By \eqref{eq3.3},
\begin{equation}\label{eq4.3}
 \sup_{B_{1/2}}|D^2u|\le n\varphi'(0)=nLe^{\gamma A}.
\end{equation}
The choices $A=4L$ and $\kappa=128L$ imply
$\gamma A=2048C_0L^2$. Since $\log L\le L^2$ and
$L^2=(1+M)^2\le2(1+M^2)$, the last expression in \eqref{eq4.3} is
bounded by $C\exp(CM^2)$ with $C=C(n,\alpha)$. This proves
\eqref{eq1.3}.
\end{proof}

\subsection*{The general right-hand side}

\begin{proof}[Proof of Theorem~\ref{thm1.2}]
The argument of the modulus in \eqref{eq3.2} suggests taking
$s=\varphi(d)$ as the independent variable. If $d$ is a positive
constant multiple of $G(s)$, implicit differentiation gives
\[
 \frac{\varphi(d)}{d\varphi'(d)}
 =\frac{sG'(s)}{G(s)} .
\]
For the function in \eqref{eq4.2} we may take
$G(s)=(e^{\gamma s}-1)/\gamma$. Multiplying this function by a positive
factor $E(s)$ adds $sE'(s)/E(s)$ to the last quotient. We choose the
factor so that the additional term dominates $C_0\omega_f(s)$ while
the resulting inverse function has finite derivative at the origin.

\medskip\noindent
\emph{A differentiable majorant of the modulus.}
Put $f_1=\max_{\mathcal K}f$ and define
\begin{equation}\label{eq4.4}
 \eta(s)=2C_0\int_1^2\omega_f(st)\dd t
        =\frac{2C_0}{s}\int_s^{2s}\omega_f(r)\dd r,
 \qquad 0<s\le A.
\end{equation}
To verify the regularity of $\eta$, first recall that $\mathcal K$ is
convex. A segment of length at most $r+t$ in $\mathcal K$ can be
split into two segments of lengths at most $r$ and $t$, respectively.
Taking differences of $f$ along these segments gives
$\omega_f(r+t)\le\omega_f(r)+\omega_f(t)$. Monotonicity therefore yields
\[
 |\omega_f(r)-\omega_f(t)|\le\omega_f(|r-t|).
\]
Since $f$ is uniformly continuous on $\mathcal K$, the right-hand
side tends to zero as $|r-t|\to0$. Thus $\omega_f$ is continuous.
The first formula in \eqref{eq4.4} shows that $\eta$ is nondecreasing,
and the second shows that $\eta$ is $C^1$ for $s>0$. Moreover,
\[
 2C_0\omega_f(s)\le\eta(s)\le2C_0\omega_f(2s),
 \qquad \lim_{s\downarrow0}\eta(s)=0 .
\]
Changing variables $r=2t$ and using $0<f\le f_1$ on $\mathcal K$,
we obtain
\begin{equation}\label{eq4.5}
 \begin{aligned}
 \int_0^A\frac{\eta(t)}{t}\dd t
 &\le 2C_0\int_0^{2A}\frac{\omega_f(r)}{r}\dd r\\
 &\le 2C_0\left[\mathcal D_f+f_1\log(2A)\right]<\infty .
 \end{aligned}
\end{equation}
In the second line we split the integral at $1$ and used
$\omega_f(r)\le f_1$ on $[1,2A]$.

\medskip\noindent
\emph{Construction of the inverse function.}
Prescribe $sE'(s)/E(s)=\eta(s)$ and $E(A)=1$.
Integrating $(\log E)'=\eta(s)/s$ from $s$ to $A$ leads to
$G(0)=0$ and
\begin{equation}\label{eq4.6}
 G(s)=\frac{e^{\gamma s}-1}{\gamma}
       \exp\!\left(-\int_s^A\frac{\eta(t)}{t}\dd t\right),
 \qquad 0<s\le A .
\end{equation}
Differentiation gives
\begin{equation}\label{eq4.7}
 G'(s)=\exp\!\left(-\int_s^A\frac{\eta(t)}{t}\dd t\right)
 \left[e^{\gamma s}+\eta(s)\frac{e^{\gamma s}-1}{\gamma s}\right].
\end{equation}
The exponential factor is positive and nondecreasing. Since
\[
 \frac{e^{\gamma s}-1}{\gamma s}=\int_0^1 e^{\gamma st}\dd t
\]
is increasing and $\eta$ is nonnegative and nondecreasing, the bracket
in \eqref{eq4.7} is positive and increasing as well. Hence $G$ is
strictly increasing and convex. It is $C^2$ for $s>0$.
The quotient $(e^{\gamma s}-1)/(\gamma s)$ tends to $1$ as $s\downarrow0$, while
$\eta(s)\to0$. Equations \eqref{eq4.5}--\eqref{eq4.7} now give
\begin{equation}\label{eq4.8}
 G'(0)=\lim_{s\downarrow0}\frac{G(s)}s
      =\lim_{s\downarrow0}G'(s)
      =\exp\!\left(-\int_0^A\frac{\eta(t)}{t}\dd t\right)>0 .
\end{equation}
This is where the Dini condition enters. Finiteness of the integral
prevents the derivative of $G$ from vanishing at zero.

Normalize the inverse by setting
\begin{equation}\label{eq4.9}
 \delta=\frac{G(A)}{LG'(A)},\qquad
 d=\frac{G(s)}{LG'(A)},\qquad \varphi(d)=s,\qquad 0\le s\le A .
\end{equation}
By \eqref{eq4.7}, $G'(A)\ge e^{\gamma A}$. Therefore
\[
 0<\delta\le\frac{1-e^{-\gamma A}}{\gamma L}<\frac1{16}.
\]
Since $G$ is $C^2$ in the interior and $G'$ is continuous and positive
up to both endpoints, the inverse function theorem gives
$\varphi\in C^1([0,\delta])\cap C^2((0,\delta))$. In particular,
\[
 \varphi(0)=0,\qquad \varphi(\delta)=A,\qquad
 \varphi'(d)=\frac{LG'(A)}{G'(\varphi(d))}\ge L.
\]
The last inequality follows from monotonicity of $G'$.
Differentiating $G(\varphi(d))=LG'(A)d$ twice yields
\[
 \varphi''(d)=-\frac{G''(\varphi(d))}{G'(\varphi(d))}\varphi'(d)^2
 \le0 .
\]
When $\omega_f\equiv0$, we have $G(s)=(e^{\gamma s}-1)/\gamma$
and $G'(A)=e^{\gamma A}$. Solving \eqref{eq4.9} for $s$ then recovers
exactly \eqref{eq4.2}.

\medskip\noindent
\emph{Exclusion of a positive maximum and the final bound.}
For $0<d<\delta$ and $s=\varphi(d)$, logarithmic differentiation in
\eqref{eq4.6} and the normalization \eqref{eq4.9} give
\[
 \begin{aligned}
 \frac{\varphi(d)}{d\varphi'(d)}-1
 &=\frac{sG'(s)}{G(s)}-1\\
 &=\frac{\gamma s}{1-e^{-\gamma s}}-1+\eta(s)\\
 &\ge\frac{\gamma s}{2}+2C_0\omega_f(s)\\
 &=2C_0\big[\kappa\varphi(d)+\omega_f(\varphi(d))\big].
 \end{aligned}
\]
We used \eqref{eq4.1} and the bound $\eta(s)\ge2C_0\omega_f(s)$ from \eqref{eq4.4}. Since $\kappa\varphi(d)>0$, this contradicts the necessary
condition \eqref{eq3.2} for a positive maximum. It follows from
\eqref{eq3.3} and \eqref{eq4.8} that
\[
 \sup_{B_{1/2}}|D^2u|
 \le n\varphi'(0)=\frac{nLG'(A)}{G'(0)}
 =nLG'(A)\exp\!\left(\int_0^A\frac{\eta(t)}{t}\dd t\right).
\]
At $s=A$, \eqref{eq4.7} and $\eta(A)\le2C_0 f_1$ imply
\[
 G'(A)= e^{\gamma A}+\eta(A)\frac{e^{\gamma A}-1}{\gamma A}
 \le e^{\gamma A}\left(1+\frac{2C_0 f_1}{\gamma A}\right).
\]
Combining these bounds with \eqref{eq4.5} gives
\[
 \sup_{B_{1/2}}|D^2u|
 \le nL\left(1+\frac{2C_0 f_1}{\gamma A}\right)
 \exp\!\left\{\gamma A+2C_0\big[\mathcal D_f+f_1\log(2A)\big]\right\}.
\]
Finally, $\gamma A=2048C_0 L^2$, $A=4L$ and $L\ge1$, so
\[
 1+\frac{2C_0 f_1}{\gamma A}\le 1+\frac{f_1}{1024},
 \qquad
 \log(2A)=\log 8+\log L\le \log 8+L^2 .
\]
Using $L^2\le2(1+M^2)$ and recalling that $C_0$ depends only on
$n,\alpha,f_0$, we obtain \eqref{eq1.6} with a constant depending only
on $n,\alpha,f_0,f_1$.
\end{proof}

\section*{Declaration on the use of generative AI}
The author used generative AI tools to explore proof strategies,
check intermediate calculations, organize the bibliography, and
draft and edit the manuscript.


\begin{thebibliography}{99}
\setlength{\itemsep}{2pt plus .5pt minus .5pt}
\setlength{\parskip}{0pt}
\raggedright
\bibitem{cns}
L. Caffarelli, L. Nirenberg and J. Spruck, The Dirichlet problem for nonlinear second-order elliptic equations. III. Functions of the eigenvalues of the Hessian, \emph{Acta Math.} \textbf{155} (1985), 261--301.

\bibitem{czz}
R. Chen, X. Zhou and R. Zhu, Interior $C^{2,\alpha}$ regularity for the quadratic Hessian equation, \href{https://arxiv.org/abs/2608.29484v3}{arXiv:2608.29484v3}, 2026.

\bibitem{dxz}
W. Dong, S. Xu and R. Zhang, Pogorelov interior estimates for sum-of-Hessians equations, \href{https://arxiv.org/abs/2603.15345v2}{arXiv:2603.15345v2}, 2026.

\bibitem{fan}
Z. Fan, \href{https://arxiv.org/abs/2509.03217}{Hessian estimates for the sigma-2 equation with variable right-hand side terms in dimension 4}, \emph{Adv. Math.} \textbf{494} (2026), 110953.

\bibitem{gar}
L. G{\aa}rding, An inequality for hyperbolic polynomials, \emph{J. Math. Mech.} \textbf{8} (1959), 957--965.

\bibitem{gq}
P. Guan and G. Qiu, \href{https://doi.org/10.1215/00127094-2019-0001}{Interior $C^2$ regularity of convex solutions to prescribing scalar curvature equations}, \emph{Duke Math. J.} \textbf{168} (2019), 1641--1663.

\bibitem{hlt}
J.-Y. Hung, J. Liu and N. Trudinger, A new approach to interior estimates for fully nonlinear elliptic equations, \href{https://arxiv.org/abs/2610.15457v3}{arXiv:2610.15457v3}, 2026.

\bibitem{lrw}
C. Li, C. Ren and Z. Wang, \href{https://doi.org/10.1007/s00526-019-1623-z}{Curvature estimates for convex solutions of some fully nonlinear Hessian-type equations}, \emph{Calc. Var. Partial Differential Equations} \textbf{58} (2019), Paper No.~188.

\bibitem{lir}
P. Li and C. Ren, Pogorelov type $C^2$ estimates for sum Hessian equations, \href{https://arxiv.org/abs/2504.06711}{arXiv:2504.06711}, 2025.

\bibitem{lw}
Z. Li and K. Wu, Interior Hessian estimates for the quadratic Hessian equation, \href{https://arxiv.org/abs/2608.23233v2}{arXiv:2608.23233v2}, 2026.

\bibitem{lwq}
Z. Li and K. Wu, Interior Hessian estimates for $k$-convex solutions of Hessian quotient equations, \href{https://arxiv.org/abs/2610.18252}{arXiv:2610.18252}, 2026.

\bibitem{lt}
M. Lin and N. S. Trudinger, On some inequalities for elementary symmetric functions, \emph{Bull. Austral. Math. Soc.} \textbf{50} (1994), 317--326.

\bibitem{lr}
Y. Liu and C. Ren, \href{https://doi.org/10.1016/j.jfa.2022.109726}{Pogorelov type $C^2$ estimates for sum Hessian equations and a rigidity theorem}, \emph{J. Funct. Anal.} \textbf{284} (2023), 109726.

\bibitem{ly}
J. Lu and J. Yan, Interior estimates for inhomogeneous Hessian quotient equations, \href{https://arxiv.org/abs/2612.24198}{arXiv:2612.24198}, 2026.

\bibitem{msy}
M. McGonagle, C. Song and Y. Yuan, \href{https://doi.org/10.1016/j.anihpc.2018.07.001}{Hessian estimates for convex solutions to quadratic Hessian equation}, \emph{Ann. Inst. H. Poincar\'e C Anal. Non Lin\'eaire} \textbf{36} (2019), 451--454.

\bibitem{my}
X. Mei and J. Yan, Interior $C^2$ estimate for semi-convex solutions to a class of Hessian quotient equations in arbitrary dimensions, \href{https://arxiv.org/abs/2604.23349}{arXiv:2604.23349}, 2026.

\bibitem{pog}
A. V. Pogorelov, \emph{The Minkowski Multidimensional Problem}, V. H. Winston \& Sons, Washington, DC, 1978.

\bibitem{qiuajm}
G. Qiu, \href{https://doi.org/10.1353/ajm.2024.a928319}{Interior curvature estimates for hypersurfaces of prescribing scalar curvature in dimension three}, \emph{Amer. J. Math.} \textbf{146} (2024), 579--605.

\bibitem{qiu}
G. Qiu, \href{https://doi.org/10.1007/s11464-023-0156-0}{Interior Hessian estimates for $\sigma_2$ equations in dimension three}, \emph{Front. Math.} \textbf{19} (2024), 577--598.

\bibitem{qy}
G. Qiu and J. Yan, Interior estimates for Hessian quotient equations, \href{https://arxiv.org/abs/2609.24549}{arXiv:2609.24549}, 2026.

\bibitem{rs}
C. Y. Ren and X. L. Sun, Interior $C^2$ estimates for 2-sum Hessian equations, \href{https://arxiv.org/abs/2610.09490}{arXiv:2610.09490}, 2026.

\bibitem{sy20}
R. Shankar and Y. Yuan, \href{https://arxiv.org/abs/1911.04246}{Hessian estimate for semiconvex solutions to the sigma-2 equation}, \emph{Calc. Var. Partial Differential Equations} \textbf{59} (2020), Paper No.~30.

\bibitem{sy25}
R. Shankar and Y. Yuan, \href{https://arxiv.org/abs/2305.12587}{Hessian estimates for the $\sigma_2$ equation in dimension four}, \emph{Ann. of Math. (2)} \textbf{201} (2025), 489--513.

\bibitem{urb}
J. Urbas, On the existence of nonclassical solutions for two classes of fully nonlinear elliptic equations, \emph{Indiana Univ. Math. J.} \textbf{39} (1990), 355--382.

\bibitem{wy}
M. Warren and Y. Yuan, \href{https://arxiv.org/abs/0712.0106}{Hessian estimates for the sigma-2 equation in dimension 3}, \emph{Comm. Pure Appl. Math.} \textbf{62} (2009), 305--321.
\end{thebibliography}
\end{document}